\documentclass[11pt]{amsart}
\usepackage[T1]{fontenc}
\usepackage[utf8]{inputenc}
\usepackage{amsmath,amssymb,amsthm,mathtools}
\usepackage{xcolor}
\usepackage[colorlinks=true,linkcolor=blue,citecolor=blue,urlcolor=blue]{hyperref}
\newtheorem{theorem}{Theorem}[section]
\newtheorem{proposition}[theorem]{Proposition}
\newtheorem{lemma}[theorem]{Lemma}
\newtheorem{corollary}[theorem]{Corollary}
\theoremstyle{definition}

\theoremstyle{remark}
\newtheorem{remark}[theorem]{Remark}
\newcommand{\Z}{\mathbb Z}
\newcommand{\supp}{\operatorname{supp}}
\newcommand{\dist}{\operatorname{dist}}

\title{Expansivity constants of powers of almost minimal subshifts}
\author{Alfonso Artigue}
\date{Draft, October 16, 2026}
\begin{document}
\begin{abstract}
We construct an infinite almost minimal subshift for which all of its positive
powers have a common expansivity constant.
Also, for the almost primitive substitution
$0\mapsto00$, $1\mapsto101$ we show that its odd powers have a common expansivity constant, whereas for its dyadic powers the expansivity constant converge to zero. 
For these purposes we give a criterion for injectivity of sampling along arithmetic progressions in binary subshifts.
\end{abstract}
\maketitle

\section{Introduction}
Let $(X,d)$ be a compact metric space.
A homeomorphism $f:X\to X$ is \emph{expansive} if there exists $c>0$ such
that, for every pair of distinct points $x,y\in X$, there is an integer
$j\in\Z$ with
\[
d(f^j(x),f^j(y))>c.
\]
Such a number $c$ is called an \emph{expansivity constant}.
Thus distinct points can remain close for a long time, but they cannot remain
uniformly close throughout their entire orbits.

Expansive homeomorphisms were introduced by Utz in 1950 under the name of
\emph{unstable homeomorphisms}~\cite{Utz}. Already in that paper, Utz observed
that every nonzero integer power of an expansive homeomorphism is expansive.
In particular, observing an expansive system only at times in $n\Z$ still
allows one to distinguish every pair of points, provided that the separation
scale is chosen appropriately.

This qualitative observation leads to a quantitative question. For a fixed
compatible metric $d$, define
\[
\gamma_d(f)=\sup\{c>0:c\text{ is an expansivity constant of }f\}.
\]
Since an expansivity constant for $f^n$ is also one for $f$, we have
\[
0<\gamma_d(f^n)\le\gamma_d(f)\qquad(n\ge1).
\]
How much separation is lost when the system is observed at increasingly
sparse, equally spaced times? More precisely, must
\[
\gamma_d(f^n)\longrightarrow0\qquad\text{as }n\to\infty
\]
whenever $X$ is infinite?

Sun~\cite{Sun} studied the exponential rates of decay of these constants and
related them to topological entropy and box dimension. In particular, if the
topological entropy is positive and the metric has finite upper box
dimension, then the expansivity constants of the powers decay exponentially.
At the qualitative level, positive topological entropy already forces
$\gamma_d(f^n)\to0$ for every compatible metric. Indeed, if a fixed positive
scale were an expansivity constant for infinitely many powers, a fixed
finite open cover of sufficiently small mesh would be a generator for all
of those powers. Its cardinality would bound their entropies uniformly,
contradicting $h_{\mathrm{top}}(f^n)=n h_{\mathrm{top}}(f)>0$ as the exponents
tend to infinity.

The possible failure of convergence is therefore confined to zero-entropy
systems. A theorem of Fathi~\cite{Fathi} narrows the setting further: an
expansive homeomorphism of a compact metric space of positive topological
dimension has positive topological entropy. Consequently, any counterexample
must be totally disconnected and hence, up to topological conjugacy, a
subshift. The question is thus not whether a complicated system can retain
a uniform separation scale, but whether a zero-entropy symbolic system can
do so.

In joint work with Ferrari and Groisman~\cite{AFG}, we investigated this
question through its connection with \emph{doubly-asymptotic pairs}, that is,
distinct points $x,y$ such that $d(f^j(x),f^j(y))\to0$ as $j\to\pm\infty$.
We showed, in particular, that the existence of such a pair gives exponential
decay for a hyperbolic metric. We also identified quasiminimal systems as a
natural setting in which to look for uniformly positive constants.
Recall that a subshift is \emph{quasiminimal} if it has only finitely many
subshifts. By \cite[Corollary~6.9]{AFG}, if an expansive homeomorphism of an
infinite compact metric space satisfies
\[
\inf_{n\ge1}\gamma_d(f^n)>0,
\]
then it contains a transitive quasiminimal Cantor subsystem. This necessary
condition suggests looking among systems with very few subsystems, rather
than among systems with rich orbit complexity.

In this paper, we show that the separation scale need not decrease at all.
We construct an infinite almost minimal binary subshift for which
\[
\gamma_d(\sigma^n)=1\qquad\text{for every }n\ge1
\]
in the usual symbolic metric. Here a subshift containing the fixed point $0^{\Z}$ and at
least one other point is \emph{almost minimal} if its only proper nonempty
subsystem is $\{0^{\Z}\}$. Equivalently, every nonzero point has dense
two-sided orbit. In particular, almost minimality implies quasiminimality.

The construction follows from a general criterion for injectivity of
arithmetic sampling. We consider symbolic rank-one systems built by placing
two copies of a word on either side of a zero spacer. The criterion separates
two ingredients: a geometric condition on the spacer lengths, which yields
rigidity of supports at finite Hausdorff distance, and an arithmetic condition
on the displacements between copies, which ensures that sampling distinguishes
points. Prescribing these displacements to be factorials plus one makes the
arithmetic condition hold for every sampling step.

As a second application, we study the substitution
\[
\tau(0)=00,\qquad \tau(1)=101.
\]
This is an almost primitive substitution in the framework of
Yuasa~\cite{Yuasa}, and a particular case of the family studied by Eichinger
and Gohlke~\cite{EichingerGohlke}. In their notation,
\[
a\mapsto a^p,\qquad b\mapsto ba^{k_1}ba^{k_2}\cdots ba^{k_r},
\]
it corresponds to $p=r=2$, $k_1=1$, $k_2=0$, after identifying $a=0$ and
$b=1$. We encountered it in Salo's discussion of quasiminimal
subshifts~\cite{Salo}. Its expansivity constants exhibit a contrasting
behavior:
\[
\gamma_d(\sigma^p)=1\quad\text{for every odd }p,\qquad
\gamma_d(\sigma^{2^a})\longrightarrow0.
\]
Thus even within almost minimal systems, the constants of the powers can
either stay uniformly positive or have lower limit zero and upper limit one.

\subsection{Notation and statements}
A \emph{binary subshift} is a closed subset of $\{0,1\}^{\Z}$ invariant under
the shift and its inverse. We use the convention $(\sigma x)_i=x_{i+1}$ and
the usual symbolic metric
\[
d(x,y)=2^{-\min\{|i|:x_i\ne y_i\}}\quad(x\ne y),\qquad d(x,x)=0.
\]
Our constructions belong to the class of symbolic rank-one systems; see Gao and Hill~\cite{GaoHill}
for this framework. Starting with $v_0=1$, choose positive integer
\emph{spacer lengths} $g_m$ and set
\begin{equation}\label{eq:construction}
v_{m+1}=v_m0^{g_m}v_m,\qquad
\ell_m=|v_m|,\qquad h_m=\ell_m+g_m.
\end{equation}
Thus $h_m$ is the displacement between the beginnings of the two copies and
$\ell_{m+1}=\ell_m+h_m$. Let $X$ consist of all bi-infinite binary sequences
whose finite factors occur in some $v_m$. For $n\ge1$, define the
\emph{arithmetic sampling map}
\[
\pi_n:X\longrightarrow\{0,1\}^{\Z},\qquad
\pi_n(x)=(x_{jn})_{j\in\Z}.
\]
The geometric assumption in our criterion is
\begin{equation}\label{eq:geometry}
1\le g_0<g_1<\cdots,\qquad g_{m+1}-g_m\longrightarrow\infty.
\end{equation}
For a given modulus $n$, the arithmetic assumption is that for every $m$
there is $N>m$ such that
\begin{equation}\label{eq:coverage}
\left\{\sum_{j=m}^{N-1}\eta_jh_j\bmod n:
                  \eta_j\in\{0,1\}\right\}=\Z/n\Z.
\end{equation}
The geometric assumption allows us to pass from bounded Hausdorff distance
between supports to equality up to translation. We use this rigidity to
reduce injectivity of arithmetic sampling to the separation of translates.

\begin{theorem}[Sampling criterion]\label{thm:criterion}
Assume \eqref{eq:geometry}. Then $X$ is infinite and almost minimal.
If an integer $n\ge1$ satisfies \eqref{eq:coverage} for every $m\ge0$, then
$\pi_n$ is injective and
\[
\gamma_d(\sigma^n|_X)=1.
\]
If \eqref{eq:coverage} holds for every $n\ge1$, then for every compatible
metric $\rho$ on $X$,
\[
\inf_{n\ge1}\gamma_\rho(\sigma^n|_X)>0.
\]
\end{theorem}

\begin{theorem}[A factorial construction]\label{thm:factorial}
There is an infinite almost minimal binary subshift $Y$ such that
\[
\gamma_d(\sigma^n|_Y)=1\qquad(n\ge1).
\]
It is obtained from \eqref{eq:construction} by prescribing
\[
h_m=(m+3)!+1,\qquad g_m=h_m-\ell_m.
\]
For every compatible metric $\rho$ on $Y$,
$\inf_{n\ge1}\gamma_\rho(\sigma^n|_Y)>0$.
\end{theorem}

\begin{theorem}[An almost primitive substitution]\label{thm:substitution}
Let $X_\tau$ be the subshift associated with $\tau(0)=00$, $\tau(1)=101$.
Then
\[
\gamma_d(\sigma^p|_{X_\tau})=1\quad(p\ge1\text{ odd}),\qquad
\lim_{a\to\infty}\gamma_d(\sigma^{2^a}|_{X_\tau})=0.
\]
Consequently,
\[
\liminf_{n\to\infty}\gamma_d(\sigma^n|_{X_\tau})=0,\qquad
\limsup_{n\to\infty}\gamma_d(\sigma^n|_{X_\tau})=1.
\]
Moreover, $\gamma_d(\sigma^2|_{X_\tau})=1/2$.
\end{theorem}

\section{The sampling criterion}\label{sec:criterion}
The constructions considered here are symbolic rank-one systems. We use
their standard decomposition into expected occurrences of building blocks;
see Gao and Hill~\cite{GaoHillIsomorphism}. In our setting, the strictly
increasing spacer lengths give a direct description of these occurrences
through a gap threshold. We include the elementary arguments needed below
to keep the proof self-contained.

\subsection{Canonical blocks and almost minimality}
For this subsection assume only that the positive integers $g_m$ are strictly
increasing, and hence tend to infinity. The language definition makes $X$
closed and shift invariant. The increasing prefixes $v_m$ define a
right-infinite word $u$. Define $x^+_i=0$ for $i<0$ and $x^+_i=u_i$ for
$i\ge0$.

\begin{remark}\label{rem:boundarypoint}
The point $x^+$ belongs to $X$. Indeed, any window crossing its zero boundary
occurs across the gap preceding the second copy of $v_m$ in $v_{m+1}$ when
$m$ is sufficiently large. Windows entirely to the right occur in prefixes
$v_m$, and all-zero windows occur in sufficiently long spacers.
Also $0^{\Z}\in X$, because the spacer lengths tend to infinity.
In particular, every factor of every $v_m$ occurs in a point of $X$, so the
language of $X$ is exactly the set of finite factors of the words $v_m$.
\end{remark}

The \emph{support} of a point $x$ is
\[
\supp(x)=\{i\in\Z:x_i=1\}.
\]
A \emph{finite gap} is a pair of consecutive support positions $a<b$,
with \emph{length} $b-a-1$.

\begin{lemma}\label{lem:canonical}
For nonzero $x\in X$ and $m\ge0$, join consecutive ones whenever the
intervening gap has length less than $g_m$. Every resulting component,
from its first to its last position, spells exactly $v_m$.
We call these the \emph{canonical level-$m$ blocks}. Every one belongs to a
unique such block. Every finite gap has length in $\{g_j:j\ge0\}$.
\end{lemma}
\begin{proof}
For $N\ge m$, the construction decomposes $v_N$ into copies of $v_m$
separated by gaps of length at least $g_m$. Every internal gap of $v_m$
has length less than $g_m$. These statements follow by induction.

Fix a one of $x$ and realize increasingly large windows around it inside
words $v_N$, taking $N\ge m$. Its offset within the containing copy of
$v_m$ has finitely many possibilities, so is constant along a subsequence.
This yields a copy of $v_m$ in $x$ containing the chosen one. Reading
sufficiently large windows of the same occurrences also gives at least
$g_m$ zeros immediately before and after the copy. Indeed, the containing
words include the entire window, so for large windows these margins lie
inside the ambient word, even if the selected copy was initially chosen
near one of its ends. The ones of this copy therefore form exactly a
component for the joining rule. This proves existence and uniqueness.
Finally, a finite gap together with its endpoint ones is a factor of some
$v_N$, and hence has length one of the $g_j$.
\end{proof}

\begin{corollary}\label{cor:canonical}
Every nonzero point contains $v_m$ for every $m$ and has infinite support.
Fix $m$ and call finite gaps of length at least $g_m$ \emph{large}.
Between consecutive large gaps there is exactly one canonical $v_m$ block.
If there is a first large gap, the support before it is exactly one copy of
$v_m$, preceded by an infinite zero tail. The analogous statement holds at
a last large gap. Every nonzero point has at least one large gap.
\end{corollary}
\begin{proof}
The canonical components are precisely the groups separated by large gaps.
A copy of $v_{m+1}$ contains a gap of length $g_m$, proving existence of a
large gap. Since $v_m$ has $2^m$ ones, the support of any nonzero point is
infinite. The statements concerning the regions between and beyond large
gaps follow directly from the component description in
Lemma~\ref{lem:canonical}.
\end{proof}

\begin{proposition}\label{prop:almostminimal}
The subshift $X$ is infinite and almost minimal.
\end{proposition}
\begin{proof}
Every word in the language occurs in some $v_m$, which in turn occurs in
every nonzero point by Lemma~\ref{lem:canonical}. Thus every nonzero point
has dense two-sided orbit. The shifts of $x^+$ are all distinct, since it
has a first one, proving infinitude.
\end{proof}

\subsection{Hausdorff rigidity of supports}
For nonempty subsets $A,B\subset\Z$, the \emph{Hausdorff distance}, allowed
to take the value $+\infty$, is
\[
d_H(A,B)=\max\left\{\sup_{a\in A}\dist(a,B),
                         \sup_{b\in B}\dist(b,A)\right\},
\qquad \dist(a,B)=\inf_{b\in B}|a-b|.
\]
If $y=\sigma^t x$, then the Hausdorff distance between their supports is
at most $|t|$. Under \eqref{eq:geometry}, the converse holds at the level
of orbit membership.

\begin{proposition}\label{prop:rigidity}
Assume \eqref{eq:geometry}. If nonzero points $x,y\in X$ have supports at
finite Hausdorff distance, then $y=\sigma^t x$ for some $t\in\Z$.
\end{proposition}
\begin{proof}
Put $A=\supp(x)$, $B=\supp(y)$, and choose an integer $C\ge1$ with
$d_H(A,B)\le C$. Take $M\ge1$ sufficiently large that
\[
g_M>4C+2,\qquad \ell_M>2C+1,\qquad
 g_{j+1}-g_j>2C\quad(j\ge M-1).
\]
Call gaps of length at least $g_M$ large.
For a large gap $(a,b)$ of $A$, no point of $B$ lies in $(a+C,b-C)$:
such a point would have distance greater than $C$ from $A$.
There are points of $B$ within $C$ of both endpoints. Hence
\[
a'=\max(B\cap(-\infty,a+C]),\qquad
b'=\min(B\cap[b-C,\infty))
\]
exist, are consecutive points of $B$, and satisfy
$|a'-a|\le C$ and $|b'-b|\le C$.
The gap lengths differ by at most $2C$. Both belong to $\{g_j\}$, and a
length with index at least $M$ is more than $2C$ from every other possible
length. Thus the lengths agree, the new gap is large, and
\begin{equation}\label{eq:endpointshifts}
a'-a=b'-b.
\end{equation}

Apply the construction also from $B$ to $A$. A gap mapped there and back
has its left endpoint moved by at most $2C$. Distinct large-gap left
endpoints are separated by more than $2C$, since consecutive large gaps
have a full block $v_M$ between them. The two constructions are therefore
inverse bijections. Each left endpoint moves by at most $C$, so they
preserve order and send consecutive large gaps to consecutive large gaps.

Let $(a,b)$ and $(c,d)$ be consecutive large gaps of $A$, with corresponding
gaps $(a',b')$ and $(c',d')$ in $B$. The intervening blocks give
\[
c-b=\ell_M-1=c'-b'.
\]
Together with \eqref{eq:endpointshifts}, this implies that the displacements
of all four endpoints agree. Propagating through the ordered gaps yields
one integer $s$ translating every large gap and every intervening $v_M$
block. Finite Hausdorff distance implies that $A$ is bounded below if and
only if $B$ is, and likewise above. At a first or last large gap there is
exactly one exterior $v_M$ block, followed on its other side by an infinite
zero tail, by Corollary~\ref{cor:canonical}. These blocks are translated by
the same $s$. There is at least one large gap. Thus the correspondence
covers the entire supports: $B=A+s$ and $y=\sigma^{-s}x$.
\end{proof}

\subsection{Proof of the sampling criterion}
We now relate the positions of canonical blocks to arithmetic sampling.
\begin{remark}\label{rem:starts}
For $N>m$, the starting positions of the canonical $v_m$ blocks inside
$v_N$, relative to its beginning, are exactly
\begin{equation}\label{eq:starts}
\left\{\sum_{j=m}^{N-1}\eta_jh_j:\eta_j\in\{0,1\}\right\}.
\end{equation}
This follows by choosing a left ($\eta_j=0$) or right ($\eta_j=1$) child
at each level.
\end{remark}

\begin{lemma}\label{lem:samplingHD}
Fix $n\ge1$ and assume that \eqref{eq:coverage} holds for $m=0$ and some
$N>0$. Then:
\begin{enumerate}
\item no nonzero point has identically zero image under $\pi_n$;
\item there is $C_n<\infty$ such that nonzero points with equal samples
have supports at Hausdorff distance at most $C_n$.
\end{enumerate}
\end{lemma}
\begin{proof}
Since $v_0=1$, every translate of $v_N$ contains a one in each residue class
modulo $n$. Every one of $x$ lies in a canonical $v_N$ block, and hence
within $\ell_N-1$ of a one at a position in $n\Z$. Equal samples make this
a one of $y$ as well. Interchanging the points gives the Hausdorff bound
with $C_n=\ell_N-1$. This proves the second assertion.
The same reasoning shows that a nonzero point has at least one one in
$n\Z$, proving the first assertion.
\end{proof}

\begin{lemma}\label{lem:translates}
Assume \eqref{eq:coverage} for a fixed $n\ge1$ and every $m\ge0$.
If $x\ne0^{\Z}$ and $t\ne0$, then
$\pi_n(x)\ne\pi_n(\sigma^t x)$.
\end{lemma}
\begin{proof}
Suppose $t>0$ and choose $m$ with $g_m\ge t$.
At every final one $e$ of a canonical $v_m$ block,
$x_e=1$ and $x_{e+t}=0$, since the next gap has at least $g_m$ zeros or
there is an infinite zero tail. Choose $N$ from \eqref{eq:coverage}.
Inside any canonical $v_N$ block, the initial positions, and consequently
the final positions, of the $v_m$ blocks meet every residue class modulo
$n$. One such final position belongs to $n\Z$ and gives a sampled
discrepancy. For $t<0$, use initial positions and preceding gaps with
$g_m\ge-t$.
\end{proof}

\begin{proof}[Proof of Theorem~\ref{thm:criterion}]
Infinitude and almost minimality follow from
Proposition~\ref{prop:almostminimal}. If $\pi_n(x)=\pi_n(y)$ and one point
is zero, both are zero by Lemma~\ref{lem:samplingHD}.
Otherwise that lemma and Proposition~\ref{prop:rigidity} give
$y=\sigma^t x$. Lemma~\ref{lem:translates} forces $t=0$, proving injectivity.
Every distinct pair therefore has a $\sigma^n$ iterate differing at
coordinate zero, at distance one. Every $c\in(0,1)$ is an expansivity
constant, and no distance exceeds one, so $\gamma_d(\sigma^n)=1$.

For any compatible metric $\rho$, the set
\[
E=\{(x,y)\in X^2:x_0\ne y_0\}
\]
is nonempty, compact, and disjoint from the diagonal. Consequently
\[
\delta_\rho=\min\{\rho(x,y):(x,y)\in E\}>0.
\]
If condition~\eqref{eq:coverage} holds for every integer $n\ge1$,
injectivity provides a $\sigma^n$ iterate in $E$ for every distinct pair,
yielding $\gamma_\rho(\sigma^n)\ge\delta_\rho$ uniformly in $n$.
\end{proof}

\begin{remark}\label{rem:unit}
For $n>1$, a sufficient condition for \eqref{eq:coverage} is that some
invertible residue $b$ modulo $n$ occur infinitely often among the $h_j$.
After any prescribed level choose $n-1$ such indices. Their subset sums
include $0,b,\ldots,(n-1)b$, which exhaust all residues.
Condition~\eqref{eq:coverage} for $n=1$ is automatic.
\end{remark}

\begin{remark}
For every expansive homeomorphism $f$ and integer $k\ge1$,
\[
\inf_{n\ge1}\gamma_d((f^k)^n)=\inf_{n\ge1}\gamma_d(f^n).
\]
One inequality follows because the positive multiples of $k$ are a subset
of the positive integers. The other follows from
$\gamma_d(f^{kn})\le\gamma_d(f^n)$, since any expansivity constant for a
power is also one for the original map.
\end{remark}

\section{A factorial construction with uniform constants}
In this section we apply the sampling criterion to obtain an infinite
subshift whose positive powers share a uniform expansivity constant.
\begin{proof}[Proof of Theorem~\ref{thm:factorial}]
Starting with $\ell_0=1$, prescribe
\[
h_m=(m+3)!+1,\qquad g_m=h_m-\ell_m,\qquad
\ell_{m+1}=\ell_m+h_m.
\]
We have $g_0=6$ and
\[
g_{m+1}-g_m=h_{m+1}-2h_m=(m+2)(m+3)!-1.
\]
These differences are positive and tend to infinity. Thus all spacers are
positive and \eqref{eq:geometry} holds.
For fixed $n$, factorial divisibility gives
\[
h_m\equiv1\pmod n\qquad\text{whenever }m+3\ge n.
\]
Remark~\ref{rem:unit} gives condition~\eqref{eq:coverage} for every modulus,
and all assertions follow from Theorem~\ref{thm:criterion}.
\end{proof}

\section{The substitution \texorpdfstring{$0\mapsto00$, $1\mapsto101$}{0 to 00, 1 to 101}}
Consider again $\tau(0)=00$, $\tau(1)=101$.
This substitution lies in the family treated
by Eichinger and Gohlke~\cite{EichingerGohlke}; almost minimality for that
family is recorded in their Proposition~3.3. Our canonical-block argument
supplies the structural properties needed here directly.

Write
\[
w_0=1,\qquad w_{m+1}=w_m0^{2^m}w_m.
\]
Then $w_m=\tau^m(1)$ and
\[
g_m=2^m,\qquad \ell_m=(m+2)2^{m-1},\qquad
h_m=(m+4)2^{m-1}.
\]
The formulas include $\ell_0=1$ and $h_0=2$, and the geometric assumption
\eqref{eq:geometry} holds.

\subsection{Odd powers}
Fix an odd integer $p>1$. Since $\gcd(2,p)=1$, Euler's theorem gives
$2^{\varphi(p)}\equiv1\pmod p$, where $\varphi$ is Euler's totient function.
If $j=q p\varphi(p)$ with $q\ge1$, then
\[
j\equiv0\pmod p,\qquad
2^j=(2^{\varphi(p)})^{qp}\equiv1\pmod p.
\]
The factor $\varphi(p)$ ensures the second congruence, while the additional
factor $p$ ensures the first. Because $2$ is invertible modulo $p$,
\[
2^{j-1}\equiv2^{-1}\pmod p,
\qquad h_j=(j+4)2^{j-1}\equiv4\cdot2^{-1}\equiv2\pmod p.
\]
Such indices are arbitrarily large. Remark~\ref{rem:unit} gives
condition~\eqref{eq:coverage} for every odd modulus, and the sampling
criterion implies
\begin{equation}\label{eq:odd}
\gamma_d(\sigma^p|_{X_\tau})=1\qquad(p\ge1\text{ odd}).
\end{equation}
The case $p=1$ follows directly from that criterion.

\subsection{The square}
Use the point $x^+=0^{\infty}.u$ from
Remark~\ref{rem:boundarypoint}, now for the words $w_m$, with its first one
at zero, and write $S=\supp(x^+)$. Then
\begin{equation}\label{eq:support}
S=\left\{\sum_{j\ge0}\eta_jh_j:\eta_j\in\{0,1\},\ 
            \eta_j=0\text{ for all but finitely many }j\right\}.
\end{equation}
Indeed, the positions of the ones in $w_m$ are the subset sums of
$h_0,\ldots,h_{m-1}$, and the prefixes $w_m$ exhaust $u$.
The only odd coefficient is $h_1=5$, since $h_0=2$ and all $h_j$ for
$j\ge2$ are even. If $F$ is the set of subset sums omitting $h_1$, then
\[
F\subset2\Z,\qquad S=F\sqcup(F+5).
\]
Thus $x^+_{2j}=x^+_{2j+5}$ for every integer $j$.
The points $x^+$ and $\sigma^5x^+$ are distinct, for instance at coordinate
$-5$, and all their $\sigma^2$ iterates have distance at most $1/2$.
This gives $\gamma_d(\sigma^2|_{X_\tau})\le1/2$.
Conversely, any position of discrepancy can be moved by an even shift to
coordinate zero or one, so every distinct pair has a $\sigma^2$ iterate
at distance at least $1/2$. Therefore
\begin{equation}\label{eq:square}
\gamma_d(\sigma^2|_{X_\tau})=1/2.
\end{equation}
In particular, the supremal expansivity constant of every even power is
at most $1/2$.

\subsection{Dyadic powers}
For $a\ge1$, let $R_a=S\bmod2^a\subset\Z/2^a\Z$.
\begin{lemma}\label{lem:inactive}
If at least $r$ of $h_0,\ldots,h_a$ are divisible by $2^a$, then
$|R_a|\le2^{a+1-r}$.
\end{lemma}
\begin{proof}
All $h_j=(j+4)2^{j-1}$ with $j\ge a+1$ are divisible by $2^a$.
Formula~\eqref{eq:support} expresses $R_a$ as the subset sums of
$h_0,\ldots,h_a$ modulo $2^a$. Omitting the $r$ coefficients divisible by
$2^a$ leaves at most $a+1-r$ binary choices.
\end{proof}

\begin{lemma}\label{lem:many}
For every integer $r\ge2$, there is an integer $a_r\ge1$ such that at least
$r$ of the coefficients $h_0,\ldots,h_{a_r}$ are odd multiples of $2^{a_r}$.
The sequence $(a_r)_{r\ge2}$ can be chosen strictly increasing.
\end{lemma}
\begin{proof}
Recall that $h_j=(j+4)2^{j-1}$.
Define an increasing sequence of nonnegative integers by
\[
s_0=0,\qquad s_{k+1}=s_k+2^{s_k+1}.
\]
Fix $r\ge2$. For each $0\le i<r$, we have
\[
s_r-s_i
=\sum_{k=i}^{r-1}2^{s_k+1}
=2^{s_i+1}\left(1+\sum_{k=i+1}^{r-1}2^{s_k-s_i}\right).
\]
Since $s_k>s_i$ whenever $k>i$, the expression in parentheses is an odd
integer. Thus we may write
\[
s_r-s_i=2^{s_i+1}q_i,\qquad q_i\text{ odd}.
\]
Set
\[
a_r=s_r-4,\qquad j_i=a_r-s_i\quad(0\le i<r).
\]
The indices $j_0,\ldots,j_{r-1}$ are distinct. Moreover, $j_i\le a_r$ because
$s_i\ge0$, and
\[
j_i\ge a_r-s_{r-1}=2^{s_{r-1}+1}-4\ge4,
\]
where we used $s_{r-1}\ge s_1=2$.
Hence all these indices belong to $\{0,\ldots,a_r\}$.
For each of them,
\[
j_i+4=s_r-s_i=2^{s_i+1}q_i.
\]
Consequently,
\[
h_{j_i}=(j_i+4)2^{j_i-1}
=q_i\,2^{s_i+j_i}=q_i\,2^{a_r}.
\]
Since $q_i$ is odd, the $r$ coefficients have the required form.
Finally, $a_r\ge a_2=6$, and $(a_r)_{r\ge2}$ is strictly increasing because
$(s_r)$ is.
\end{proof}

\begin{lemma}\label{lem:circulargap}
Let $G_a$ be the largest circular gap between consecutive elements of $R_a$,
where the length of a circular gap is the distance between its endpoints.
Then
\[
G_a\ge\frac{2^a}{|R_a|},\qquad
\gamma_d(\sigma^{2^a}|_{X_\tau})\le2^{-\lfloor G_a/2\rfloor}.
\]
\end{lemma}
\begin{proof}
Put $q=2^a$ and choose representatives $0\le r_1<\cdots<r_k<q$ for $R_a$,
with $r_{k+1}=r_1+q$. The $k$ circular gap lengths $r_{i+1}-r_i$ sum to $q$,
proving the first inequality.
Choose an integer midpoint $c$ of an interval $[r_i,r_{i+1}]$ of maximal
length. Its circular distance from $R_a$ is $D=\lfloor G_a/2\rfloor$.
Thus $|s-c-qj|\ge D$ for all $s\in S$ and $j\in\Z$.
The nonzero point $y=\sigma^c x^+$ consequently satisfies
\[
d(\sigma^{qj}y,0^{\Z})\le2^{-D}\qquad(j\in\Z).
\]
This pair proves the upper bound on the supremal expansivity constant.
\end{proof}

\begin{proof}[Completion of the proof of Theorem~\ref{thm:substitution}]
Lemmas~\ref{lem:inactive} and \ref{lem:many} give
$|R_{a_r}|\le2^{a_r+1-r}$. Lemma~\ref{lem:circulargap} yields
\[
G_{a_r}\ge2^{r-1},\qquad
\gamma_d(\sigma^{2^{a_r}}|_{X_\tau})\le2^{-2^{r-2}}.
\]
Hence a subsequence of the dyadic constants tends to zero. Since
\[
\gamma_d(\sigma^{2^{a+1}}|_{X_\tau})
\le\gamma_d(\sigma^{2^a}|_{X_\tau}),
\]
the entire dyadic sequence tends to zero.
Together with \eqref{eq:odd} and the diameter bound $d\le1$, this proves
the assertions about the lower and upper limits. Equation~\eqref{eq:square}
proves the remaining assertion.
\end{proof}

\section*{Acknowledgements}
The author thanks Jos\'e Cueto and Claudio Qureshi for useful conversations
during the early stages of this research. The author also acknowledges the
use of Perplexity, an AI assistant, for substantial assistance in developing
the arguments and preparing the
initial drafts of the manuscript.


\begin{thebibliography}{99}
\bibitem{AFG}
A.~Artigue, L.~Ferrari and J.~Groisman,
\emph{Nonstandard analysis of asymptotic points and exponential decay of
expansivity constants}, Fund. Math. \textbf{271} (2025), 237--254.
\href{https://doi.org/10.4064/fm241014-2-7}{doi:10.4064/fm241014-2-7}.

\bibitem{EichingerGohlke}
B.~Eichinger and P.~Gohlke,
\emph{Spectral properties of Schr\"odinger operators associated with almost
minimal substitution systems}, Ann. Henri Poincar\'e \textbf{22} (2021),
1377--1427.
\href{https://doi.org/10.1007/s00023-020-00975-5}{doi:10.1007/s00023-020-00975-5}.

\bibitem{Fathi}
A.~Fathi,
\emph{Expansiveness, hyperbolicity and Hausdorff dimension},
Comm. Math. Phys. \textbf{126} (1989), 249--262.

\bibitem{GaoHill}
S.~Gao and A.~Hill,
\emph{A model for rank one measure preserving transformations},
Topology Appl. \textbf{174} (2014), 25--40.

\bibitem{GaoHillIsomorphism}
S.~Gao and A.~Hill,
\emph{Topological isomorphism for rank-1 systems},
J. Anal. Math. \textbf{128} (2016), 1--49.

\bibitem{Salo}
V.~Salo,
\emph{Decidability and universality of quasiminimal subshifts},
J. Comput. System Sci. \textbf{89} (2017), 288--314.

\bibitem{Sun}
P.~Sun,
\emph{Exponential decay of expansive constants},
Sci. China Math. \textbf{56} (2013), 2063--2067.

\bibitem{Utz}
W.~R.~Utz,
\emph{Unstable homeomorphisms},
Proc. Amer. Math. Soc. \textbf{1} (1950), 769--774.

\bibitem{Yuasa}
H.~Yuasa,
\emph{Invariant measures for the subshifts arising from non-primitive
substitutions}, J. Anal. Math. \textbf{102} (2007), 143--180.
\end{thebibliography}
\end{document}